\documentclass[12pt, reqno]{amsart}
 \usepackage{graphicx}
\usepackage{tikz}
\usepackage{tcolorbox}
\usepackage{subcaption}

\usetikzlibrary{shapes, positioning,patterns}
\usetikzlibrary{trees}
\usetikzlibrary{fit}
\usepackage{float}
\usepackage{ulem}
\usepackage[justification=centering]{caption}
\usepackage[all]{xy}
\usepackage{amsmath}
\usepackage{amsfonts}
\usepackage{amssymb}
\usepackage[utf8]{inputenc}
\usepackage[pagebackref]{hyperref}
\usepackage{cite}
\usepackage{color}

\usepackage{epic}

\usepackage{lmodern}

\numberwithin{equation}{section}

\newtheorem{thm}{Theorem}[section]

\newtheorem{lem}[thm]{Lemma}
\newtheorem{prop}[thm]{Proposition}
\newtheorem{coro}[thm]{Corollary}

\newtheorem{pf}{proof}[section]
\newtheorem{rem}[thm]{Remark}

\allowdisplaybreaks[4]

\begin{document}

\title[Multilateral Bressoud's identity]{Multilateral Bressoud's identity}

\author[K.Q. Ji]{Kathy Q. Ji}
\address[Kathy Q. Ji]{Center for Applied Mathematics and KL-AAGDM, Tianjin University, Tianjin 300072, P.R. China}
\email{kathyji@tju.edu.cn}

\author[E.Y.Y. Shen]{Erin Y.Y. Shen}
\address[Erin Y.Y. Shen]{School of Mathematics, Hohai University, Nanjing 210098,  P. R. China}
\email{shenyy@hhu.edu.cn}

\author[C.X.Y. Xu]{Clara X.Y. Xu}
\address[Clara X.Y. Xu]{Center for Applied Mathematics and KL-AAGDM, Tianjin University, Tianjin 300072, P.R. China}
\email{claraxu@tju.edu.cn}

 \date{\today}
\begin{abstract}  
In this paper, we derive multilateral extensions of Bressoud's identity for $j=1$ and $j=0$ by using bilateral Bailey pairs.
Our multilateral extension of Bressoud's identity for $j=1$ recovers Schlosser’s results, including  bilateral extensions of the Rogers-Ramanujan identities and  the G\"{o}llnitz–Gordon identities, as well as multilateral extensions of the Andrews-Gordon identities and the Andrews’ generalization of G\"{o}llnitz–Gordon identities. Moreover, our multilateral extension of Bressoud's identity for $j=0$ yields multilateral extensions of the Bressoud-Gordon identities and the Bressoud’s generalization of G\"{o}llnitz–Gordon identities. 
\end{abstract}


\maketitle

\section{Introduction}

In \cite{Bressoud-1980}, Bressoud proved an identity that implies
many classical partition theorems, such as Euler's partition theorem, the Rogers-Ramanujan identities, the  G\"{o}llnitz-Gordon identities, and so on. 
The main objective of this paper is to derive multilateral extensions of Bressoud's identity for $j=1$ and $j=0$ by using bilateral Bailey pairs. Recall that the first and second Rogers-Ramanujan identities, as given by 
\begin{align}
\sum_{n=0}^{\infty}\frac{q^{n^2}}{(q;q)_n}
&=\frac{1}{(q;q^5)_{\infty}(q^4;q^5)_{\infty}},\label{eq-R-R-1} \\[6pt]
\sum_{n=0}^{\infty}\frac{q^{n^2+n}}{(q;q)_n}
&=\frac{1}{(q^2;q^5)_{\infty}(q^3;q^5)_{\infty}},\label{eq-R-R-2}
\end{align}
were independently discovered by Rogers\cite{Rogers-1894} and Ramanujan \cite{Ramanujan-1919}.    
Here and throughout the paper,  we adopt the standard notation on $q$-series with $|q|<1$ \cite{Andrews-1976, Gasper-2004}:
\[
(a;q)_\infty =\prod_{j=0}^\infty (1-aq^j),
\]
\[ (a;q)_m=\frac{(a;q)_\infty}{(aq^m;q)_\infty},\\[6pt]
\]
\[(a_1,a_2,\ldots, a_k;q)_n=(a_1;q)_n(a_2;q)_n\cdots(a_k;q)_n,\]
and
\[(a_1,a_2,\ldots, a_k;q)_\infty=(a_1;q)_\infty(a_2;q)_\infty\cdots(a_k;q)_\infty,
\]
where $m$ is an integer and $k$ is a positive integer.
The systematic study of Rogers-Ramanujan type identities was initiated by Bailey\cite{Bailey-1947,Bailey-1948}. In \cite{Bailey-1947}, Bailey 
gave a method of obtaining transformations of
basic hypergeometric series which led to new identities of Rogers-Ramanujan type. Later, Slater\cite{Slater-1951,Slater-1952} outlined a method of obtaining identities of the Rogers-Ramanujan type and listed
130 such results. 
In 1974, Andrews\cite{Andrews-1974} obtained a generalization of  the Rogers-Ramanujan identities, known as the Andrews-Gordon identities as given by 
\begin{align}\label{eq-m1-A-G-identity}
\sum_{k_{1}\geq \cdots \geq k_{r-1}\geq 0}
\frac{q^{k_{1}^2+\cdots+{k_{r-1}^2}+k_{i}+\cdots+k_{r-1}}}{(q;q)_{k_{1}-k_{2}}\cdots(q;q)_{k_{r-2}-k_{r-1}}(q;q)_{k_{r-1}}}  
=\frac{(q^{2r+1},q^{2r-i+1},q^i;q^{2r+1})_{\infty}}{(q;q)_{\infty}},
\end{align}
where $r\geq 2$ and $1\leq i\leq r$. Note that
\eqref{eq-m1-A-G-identity} reduces to \eqref{eq-R-R-1} for $r=i=2$ and to \eqref{eq-R-R-2} for $r=2,\ i=1$. 
In \cite{Bressoud-1979, Bressoud-1980}, Bressoud
derived an even modulus analogue of the Andrews-Gordon identities 
as given by 
\begin{align}
\sum_{k_1\geq\cdots\geq k_{r-1}\geq0}\frac{q^{k_1^2+\cdots+k_{r-1}^2+k_i+\cdots+k_{r-1}}}{(q;q)_{k_1-k_2}\cdots(q;q)_{k_{r-2}-k_{r-1}}(q^2;q^2)_{k_{r-1}}}&=\frac{(q^i,q^{2r-i},q^{2r};q^{2r})_\infty}{(q;q)_\infty},\label{eq-B-G-id}
\end{align}
where \(r\geq2\) and \(1\leq i\leq r\).

The first and second G\"{o}llnitz-Gordon identities 
\begin{align}
    \sum_{n=0}^\infty\frac{q^{n^2}(-q;q^2)_n}{(q^2;q^2)_n}&=\frac{1}{(q,q^4,q^7;q^8)_\infty},\label{eq-Goll-Gor-1}\\[5pt]
    \sum_{n=0}^\infty\frac{q^{n^2+2n}(-q;q^2)_n}{(q^2;q^2)_n}&=\frac{1}{(q^3,q^4,q^5;q^8)_\infty},\label{eq-Goll-Gor-2}
\end{align}
were introduced independently by G\"{o}llnitz \cite{Gollnitz-1960,Gollnitz-1967} 
and Gordon \cite{Gordon-1965}.
  Andrews \cite{Andrews-1967} found an infinite
family of the combinatorial generalizations of the G\"{o}llnitz-Gordon identities.
This result is known as the Andrews-G\"{o}llnitz-Gordon theorem.
Later, Bressoud \cite{Bressoud-1980} extended the Andrews-G\"{o}llnitz-Gordon theorem to even moduli, which are referred to as the Bressoud-G\"{o}llnitz-Gordon theorem.
 He also developed the following generating function versions of Andrews-G\"{o}llnitz-Gordon theorem and Bressoud-G\"{o}llnitz-Gordon theorem.  
 For \(j=0\) or 1, \(k\geq2\) and \(1\leq i\leq (2k+j)/2\), Bressoud obtained that  
\begin{align}
&\sum_{N_1\geq\cdots\geq N_{k-1}\geq0}\frac{(-q^{1-2N_1};q^2)_{N_1}q^{2(N_1^2+\cdots+N_{k-1}^2+N_i+\cdots+N_{k-1})}}{(q^2;q^2)_{N_1-N_2}\cdots(q^2;q^2)_{N_{k-2}-N_{k-1}}(q^{4-2j};q^{4-2j})_{N_{k-1}}} \notag \\[5pt]
&=\frac{(q^2;q^4)_\infty(q^{2i-1},q^{4k-2i-1+2j},q^{4k-2+2j};q^{4k-2+2j})_\infty}{(q;q)_\infty}.\label{eq-B-G-G-identity}
\end{align}
Observe that \eqref{eq-B-G-G-identity} reduces to \eqref{eq-Goll-Gor-1} 
and  \eqref{eq-Goll-Gor-2} by setting $(i,j,k)=(2,1,2)$ and $(1,1,2)$, respectively.

    In $1980$, Bressoud \cite[Theorem 1]{Bressoud-1980} obtained a significant analytic identity that covers a number of classical partition identities, including the respective generalizations of the Rogers-Ramanujan identities due to Andrews \eqref{eq-m1-A-G-identity} and  Bressoud \eqref{eq-B-G-id}.
Bressoud's conjecture is motivated by the combinatorial study of Theorem 1 in \cite{Bressoud-1980}. This conjecture was eventually
settled by the works of Bressoud \cite{Bressoud-1980}, Kim and Yee\cite{Kim-Yee-2014}, Kim\cite{Kim-2018}, as well as He, Ji and Zhao\cite{He-Ji-Zhao-2022,He-Ji-Zhao-2024}.
    
    For \(j=0\) or 1, \(k\geq2\) and  \(0\leq \lambda\leq i\leq (2k+j)/2\), the generating function version of Bressoud's combinatorial identity is stated as 
\begin{align}
&\sum_{N_1\geq\cdots\geq N_{k-1}\geq0}\frac{q^{\eta(N_1^2+\cdots+N_{k-1}^2+N_i+\cdots+N_{k-1})}}{(q^\eta;q^\eta)_{N_1-N_2}\cdots(q^\eta;q^\eta)_{N_{k-2}-N_{k-1}}(q^{(2-j)\eta};q^{(2-j)\eta})_{N_{k-1}}} \notag \\[5pt]
&\quad\quad\times\prod_{s=1}^\lambda(-q^{\eta-\alpha_s-\eta N_s};q^\eta)_{N_s}\prod_{s=2}^\lambda(-q^{\eta-\alpha_s+\eta N_{s-1}};q^\eta)_\infty \notag \\[5pt]
&=\frac{(-q^{\alpha_1},\ldots,-q^{\alpha_\lambda};q^\eta)_\infty(q^{\eta(i-\frac{\lambda}{2})},q^{\eta(2k-i-\frac{\lambda}{2}+j)},q^{\eta(2k-\lambda+j)};q^{\eta(2k-\lambda+j)})_\infty}{(q^\eta;q^\eta)_\infty}.\label{eq-B-conjecture}
\end{align}
Here we assume that $\alpha_1,\alpha_2,\dots,\alpha_\lambda$ and $\eta$ are integers satisfying
\begingroup
\begin{align*}
0<\alpha_1<\cdots<\alpha_\lambda<\eta,\quad \text{and}\quad \eta&=\alpha_i+\alpha_{\lambda+1-i},\ 1\le i\le\lambda.
\end{align*}
When \(\lambda\) is odd, we have \(\eta = \alpha_{(\lambda+1)/2} + \alpha_{\lambda+1-(\lambda+1)/2} = 2\alpha_{(\lambda+1)/2}\). Hence \(\eta\) must be even in such case.
\endgroup
Notice that  setting $(\lambda,\eta,j)=(0,1,1)$ and $(0,1,0)$ reduces \eqref{eq-B-conjecture} to \eqref{eq-m1-A-G-identity} and
\eqref{eq-B-G-id}, respectively.
Meanwhile \eqref{eq-B-G-G-identity} can be recovered from \eqref{eq-B-conjecture} by setting $(\lambda, \eta, \alpha_1)=(1,2,1)$.


In recent years, there has been a great deal of work on the bilateral extensions of the Rogers-Ramanujan type identities.
Applying a bilateral Bailey pair related to $a=q^m$, Jouhet\cite{Jouhet-2010} deduced $m$-versions of the Andrews–Gordon identities as well as the generalized G\"{o}llnitz–Gordon identities for special cases. Chu and Zhang\cite{Chu-2009} proved a bilateral Bailey lemma and established twenty-five transformation formulae between unilateral and bilateral summations for nonterminating basic hypergeometric series.
From the bilateral point of view, Dousse, Jouhet and Konan\cite{Dousse-2025} obtained new $m$-versions of the Andrews–Gordon identities and the Bressoud-Gordon identities along with their companions. They also provided $m$-versions of the Bressoud and Bressoud–G\"{o}llnitz–Gordon identities.
Liu and Sun\cite{Liu-2025} found a bilateral Bailey pair related to $a=1$ arised from the $q$-binamial theorem and obtained a number of the Rogers-Ramanujan type identities by utilizing bilateral
versions of Bailey lemmas, Bailey chains and Bailey lattices. Hao, Wei and Xia\cite{Hao-2026} established some bilateral Bailey pairs and a bilateral Bailey lattice to obtain some transformation formulas. 

In 2023, Schlosser\cite{Schlosser-2023} derived a number of bilateral identities of the Rogers–Ramanujan type by analytic means. For example, 
he proved a bilateral extension of the Rogers–Ramanujan identities as given by
\begin{align}
\sum_{k=-\infty}^{\infty} \frac{q^{k^2}}{(zq; q)_k} z^{2k} &= \frac{(1/z; q)_\infty}{(1/z^2, z^2q; q)_\infty} (q^5; q^5)_\infty \notag \\
&\quad \times [(z^5 q^3, z^{-5} q^2; q^5)_\infty + z^{-1} (z^5 q^2, z^{-5} q^3; q^5)_\infty], \label{eq-bilateral-R-R-1}\\[6pt]
\sum_{k=-\infty}^{\infty} \frac{q^{k(k+1)}}{(zq; q)_k} z^{2k} &= \frac{(1/z; q)_\infty}{(1/z^2, z^2q; q)_\infty} (q^5; q^5)_\infty \notag \\
&\quad \times [(z^5 q^4, z^{-5} q; q^5)_\infty + z^{-3} (z^5 q, z^{-5} q^4; q^5)_\infty], \label{eq-bilateral-R-R-2}
\end{align}
for complex \(z\neq0\) such that \(z \notin \{q^{-1}, q^{-2}, \dots\}\).
Taking the limit $z\rightarrow 1$ in \eqref{eq-bilateral-R-R-1} and \eqref{eq-bilateral-R-R-2} gives \eqref{eq-R-R-1} and \eqref{eq-R-R-2}, respectively. In \cite{Schlosser-2023}, Schlosser also provided
a bilateral extension of the  G\"{o}llnitz–Gordon identities as given by    
\begin{align}
\sum_{k=-\infty}^{\infty} \frac{(-zq; q^2)_k q^{k^2} z^k}{(z q^2; q^2)_k}
&= \frac{(-zq, 1/z; q^2)_{\infty}}{(z^2 q^2, 1/z^2; q^2)_{\infty}} (q^8; q^8)_{\infty}
\notag \\
&\quad\times \big[(z^4 q^5, z^{-4} q^3; q^8)_{\infty} + z^{-1}(z^4 q^3, z^{-4} q^5; q^8)_{\infty}\big],
\label{eq-1.7}
\\[4pt]
\sum_{k=-\infty}^{\infty} \frac{(-zq; q^2)_k q^{k(k+2)} z^k}{(z q^2; q^2)_k}
&= \frac{(-zq, 1/z; q^2)_{\infty}}{(z^2 q^2, 1/z^2; q^2)_{\infty}} (q^8; q^8)_{\infty}
\notag \\
&\quad\times \big[(z^4 q^7, z^{-4} q; q^8)_{\infty} + z^{-3}(z^4 q, z^{-4} q^7; q^8)_{\infty}\big],
\label{eq-1.8}
\end{align}
for complex $z\neq0$ such that $z \notin \{q^{-2}, q^{-4}, q^{-6}, \dots\} \cup {\{-q^{1}, -q^{3}, -q^{5}, \dots\}}$.
The $z\rightarrow 1$ limit of \eqref{eq-1.7} gives \eqref{eq-Goll-Gor-1}
and the $z\rightarrow 1$ limit of \eqref{eq-1.8} gives \eqref{eq-Goll-Gor-2}.
Furthermore, Schlosser\cite{Schlosser-2023} gave  {{multilateral}} extensions of the Andrews–Gordon identities, the $i=r$ case of Bressoud-Gordon identities and the Andrews' generalization of the G\"{o}llnitz–Gordon identities, see Theorem \ref{thm-A-G}, \ref{thm-1.4} and \ref{thm-B-G-G-odd}.  

In \cite{Dousse-2025}, Dousse, Jouhet and Konan posed the question of whether  anyone could find  bilateral Bailey pairs that would yield Schlosser’s results. In this paper, we find appropriate bilateral Bailey pairs and  derive  multilateral extensions of Bressoud's identity for $j=1$ and $j=0$, see
Theorems \ref{thm-B-conj-odd} and \ref{thm-B-conj-even}.
These extensions yield Schlosser’s results as given in \eqref{eq-bilateral-R-R-1}-\eqref{eq-bilateral-R-R-2}, \eqref{eq-1.7}-\eqref{eq-1.8},
Theorem \ref{thm-A-G}, \ref{thm-1.4} and \ref{thm-B-G-G-odd}.  Moreover, 
Theorem \ref{thm-B-conj-even} also gives
multilateral extensions of the Bressoud-Gordon identities, the Bressoud's generalization of G\"{o}llnitz–Gordon identities as shown in Theorem \ref{thm-B-G} and \ref{thm-B-G-G-even}.


Let \(\boldsymbol{k} = (k_1, \dots, k_{r-1})\), \((q^\eta)^{\mathbb Z}=\{q^{\eta m}:m\in\mathbb Z\}\) and
\[
\Lambda^{(r-1)} := \{ \boldsymbol{k} \in \mathbb{Z}^{r-1} \mid \infty > k_1 \ge \cdots \ge k_{r-1} > -\infty \}.
\]
The following theorems hold.

\begin{thm}[A multilateral extension of Bressoud's identity for $j=1$]
\label{thm-B-conj-odd}
Let $\eta$ be a positive integer, let $0<|q|<1$,
and let $r,i,\lambda$ be integers satisfying
\[
r\geq2,\qquad1\leq i\leq r,\qquad0\leq\lambda\leq\min(i,r-1).
\]
Choose fixed real parameters $\alpha_1,\ldots,\alpha_\lambda$
such that
\[0<\alpha_1<\cdots<\alpha_{\lambda}<\eta,\qquad
\alpha_s+\alpha_{\lambda+1-s}=\eta,
\qquad 1\le s\le\lambda.
\]
Let $z\in\mathbb C\setminus\{0\}$ satisfy
\[
z^2\notin(q^\eta)^{\mathbb Z},
\qquad
-zq^{\alpha_s}\notin(q^\eta)^{\mathbb Z},
\quad 1\le s\le\lambda.
\]
Then we have the following absolutely convergent
multilateral summation:
\begin{align}
&\sum_{\boldsymbol{k}\in\Lambda^{(r-1)}}\frac{z^{2\sum_{j=1}^{r-1}k_j}q^{\eta\left(\sum_{j=1}^{r-1}k_j^2+\sum_{j=i}^{r-1}k_j\right)}}{\prod_{j=1}^{r-2}(q^{\eta};q^{\eta})_{k_j-k_{j+1}}(zq^{\eta};q^{\eta})_{k_{r-1}}}\notag\\
&\qquad\times\prod_{s=1}^\lambda (-z^{-1}q^{\eta-\alpha_s-\eta k_s};q^\eta)_{k_s}\prod_{s=2}^\lambda (-zq^{\eta-\alpha_s+\eta k_{s-1}};q^\eta)_\infty\notag\\
&=
\frac{
    \prod_{s=1}^{\lambda}(-zq^{\eta-\alpha_s};q^\eta)_\infty
    (1/z;q^\eta)_\infty
    (q^{\eta(2r-\lambda+1)};
       q^{\eta(2r-\lambda+1)})_\infty
}{
    z^{2r-2i+1}
    (z^2q^\eta;q^\eta)_\infty
    (1/z^2;q^\eta)_\infty
}
\notag\\
&\qquad\times
\Biggl[
\left(
    z^{2r-\lambda+1}q^{\eta(2i-\lambda)/2},
    z^{-(2r-\lambda+1)}
       q^{\eta(4r-2i-\lambda+2)/2};
    q^{\eta(2r-\lambda+1)}
\right)_\infty
\notag\\
&\hspace{5em}
+
z^{2r-2i+1}
\left(
    z^{2r-\lambda+1}
       q^{\eta(4r-2i-\lambda+2)/2},
    z^{-(2r-\lambda+1)}q^{\eta(2i-\lambda)/2};
    q^{\eta(2r-\lambda+1)}
\right)_\infty
\Biggr].
\label{eq-B-conj-odd}
\end{align}
\end{thm}

\begin{thm}[A multilateral extension of  Bressoud's identity for $j=0$]
\label{thm-B-conj-even}
Let $\eta$ be a positive integer, let $0<|q|<1$,
and let $r,i,\lambda$ be integers satisfying
\[
r\geq2,\qquad1\leq i\leq r,\qquad0\leq\lambda\leq\min(i,r-1).
\]
Choose fixed real parameters $\alpha_1,\ldots,\alpha_\lambda$
such that
\[
0<\alpha_1<\cdots<\alpha_\lambda<\eta,
\qquad
\alpha_s+\alpha_{\lambda+1-s}=\eta,
\quad 1\le s\le\lambda.
\]
Let $N\in\mathbb Z_{\ge0}$ and set
\[
z=q^{2\eta N},
\qquad
\sqrt{z}=q^{\eta N}.
\]
Then the following multilateral summation converges
absolutely:
\begin{align}
&\sum_{\boldsymbol{k}\in\Lambda^{(r-1)}}\frac{z^{\sum_{j=1}^{r-1}k_j}q^{\eta\left(\sum_{j=1}^{r-1}k_j^2+\sum_{j=i}^{r-1}k_j\right)}}{\prod_{j=1}^{r-2}(q^\eta;q^\eta)_{k_j-k_{j+1}}(zq^{2\eta};q^{2\eta})_{k_{r-1}}}\notag\\
&\qquad\times\prod_{s=1}^\lambda (-z^{-1/2}q^{\eta-\alpha_s-\eta k_s};q^\eta)_{k_s}\prod_{s=2}^\lambda (-\sqrt{z}q^{\eta-\alpha_s+\eta k_{s-1}};q^\eta)_\infty\notag\\
&=
\frac{\prod_{s=1}^\lambda
(-\sqrt{z}\,q^{\eta-\alpha_s};q^\eta)_\infty
(q^\eta;q^{2\eta})_\infty
(q^{\eta(2r-\lambda)};q^{\eta(2r-\lambda)})_\infty
}{
2z^{r-i}(zq^\eta;q^\eta)_\infty
(q^\eta/z;q^{2\eta})_\infty
}
\notag\\
&\quad{}\times
\Biggl[
\left(
z^{r-\frac{\lambda}{2}}q^{\eta(i-\frac{\lambda}{2})},
z^{-r+\frac{\lambda}{2}}q^{\eta(2r-i-\frac{\lambda}{2})};
q^{\eta(2r-\lambda)}
\right)_\infty
\notag\\
&\qquad\qquad{}
+z^{r-i}
\left(
z^{r-\frac{\lambda}{2}}q^{\eta(2r-i-\frac{\lambda}{2})},
z^{-r+\frac{\lambda}{2}}q^{\eta(i-\frac{\lambda}{2})};
q^{\eta(2r-\lambda)}
\right)_\infty
\Biggr].
\label{eq-B-conj-even}
\end{align}
\end{thm}
Note that for \(m>0\), we have
\[
\frac{1}{(zq^{2\eta};q^{2\eta})_{-m}}
=(zq^{(2-2m)\eta};q^{2\eta})_m.
\]
At \(z=q^{2\eta N}\), this factor vanishes for \(m>N\).
We now make some remarks on Theorems \ref{thm-B-conj-odd} and \ref{thm-B-conj-even}. 

\begin{rem}\label{rem-iden}
{\ $(1)$\ }In the proof of \eqref{eq-B-conj-odd}, the starting Bailey pair and Proposition \ref{prop-4.1} use \(z^2\notin \left(q^{\eta}\right)^{\mathbb Z}\). Each application of Corollary \ref{coro-4.2} uses \(-zq^{\alpha_s}\notin \left(q^{\eta}\right)^{\mathbb Z}\). Since \(\eta-\alpha_s=\alpha_{\lambda+1-s}\), this also ensures that \((-zq^{\eta-\alpha_s};q^\eta)_n\) is finite and nonzero for every integer \(n\). The Corollary \ref{coro-4.2} steps are absent when \(\lambda=0\).\\[7pt]
{\ $(2)$\ }In the proof of \eqref{eq-B-conj-even}, Proposition \ref{prop-4.2} adds a factor \(q^{\eta n}\). For \(k_{r-1}=-m<0\), the corresponding factor in \eqref{eq-4.19} becomes
\[
\frac{z^{-m}q^{\eta(m^2-m)}}
{(zq^{2\eta};q^{2\eta})_{-m}}
=(-1)^m(1/z;q^{2\eta})_m.
\]
For general \(z\), this expression does not tend to zero as \(m\to\infty\). Taking \(z=q^{2\eta N}\) makes it vanish for all \(m>N\). Each application of Corollary \ref{coro-4.4} requires \(-\sqrt{z}q^{\alpha_s}\notin(q^\eta)^{\mathbb Z}\). Since \(0<\alpha_s<\eta\), both choices \(\sqrt{z}=\pm q^{\eta N}\) satisfy this condition. The same holds with \(\alpha_s\) replaced by \(\eta-\alpha_s\). We choose \(\sqrt{z}=q^{\eta N}\) so that \eqref{eq-B-conj-even} reduces to Bressoud’s identity \eqref{eq-B-conjecture} with \(j=0\) when \(N=0\).
The Corollary \ref{coro-4.4} steps are absent when \(\lambda=0\).\\[7pt]
  {\ $(3)$\ }The limit of \eqref{eq-B-conj-odd} and \eqref{eq-B-conj-even} as $z\rightarrow 1$ reduces to Bressoud's identity \eqref{eq-B-conjecture} for $j=1$ and $j=0$, respectively. In \eqref{eq-B-conj-odd}, the zero of \((1/z^2;q^\eta)_\infty\) at \(z=1\) is canceled by that of \((1/z;q^\eta)_\infty\), since
\[
\lim_{z\to1}\frac{(1/z;q^\eta)_\infty}
{(1/z^2;q^\eta)_\infty}=\frac12.
\]
In \eqref{eq-B-conj-even}, we simply take \(N=0\).\\[7pt]
  {\ $(4)$\ } Substituting $(\lambda,\eta,r,i)=(0,1,2,2)$ and  $(0,1,2,1)$ into \eqref{eq-B-conj-odd} respectively yields
  the bilateral extension of the Rogers–Ramanujan identities \eqref{eq-bilateral-R-R-1} and \eqref{eq-bilateral-R-R-2}. On the right-hand sides of \eqref{eq-bilateral-R-R-1} and \eqref{eq-bilateral-R-R-2}, the denominator vanishes when \(z^2\in q^{\mathbb Z}\). At \(z=q^n\), the factor \((1/z;q)_\infty\) also vanishes. At \(z=-q^m\) or \(z^2=q^{2m+1}\), the two terms  cancel. Thus only \(z=q^{-1},q^{-2},\ldots\) need to be excluded for \(z\ne0\). \\[7pt]
  {\ $(5)$\ } Substituting $(\lambda,\eta,r,i,\alpha_1)=(1,2,2,2,1)$ and  $(1,2,2,1,1)$ into \eqref{eq-B-conj-odd} respectively gives
  the bilateral extension of the G\"{o}llnitz-Gordon identities \eqref{eq-1.7} and \eqref{eq-1.8}. Since $\alpha_1=\eta-\alpha_1=1$, the two shifted factorials
in $\alpha'_n$ in Corollary \ref{coro-4.2} cancel. On the right-hand sides of \eqref{eq-1.7} and \eqref{eq-1.8},
the denominator vanishes at $z=\pm q^m$, $m\in\mathbb Z$. At $z=q^{2n}$ and $z=-q^{-2n-1}$, $n\geq0$,
the factors $(1/z;q^2)_\infty$ and $(-zq;q^2)_\infty$
vanish, respectively.
At $z=-q^{2m}$ or $z=q^{2m+1}$, $m\in\mathbb Z$,
the two terms cancel.
Thus only $z=q^{-2},q^{-4},\ldots$ and
$z=-q,-q^3,\ldots$ need to be excluded for $z\ne0$.\\[7pt]
   {\ $(6)$\ } Setting $(\lambda,\eta)=(0,1)$ in
   \eqref{eq-B-conj-odd} and \eqref{eq-B-conj-even}
   respectively leads to
the multilateral extension of the Andrews-Gordon identities \eqref{eq-A-G}
and the multilateral extension of the Bressoud-Gordon identities \eqref{eq-B-G}. The factors in \eqref{eq-A-G} cancel in the same way as in $(4)$. When \(i=r\), the applications of Proposition \ref{prop-4.2} are also absent, and the negative tail converges without the restriction \(z=q^{2N}\). On the right-hand side of \eqref{eq-1.10}, the zeros of the denominator at \(z=q^{2n+1}\) and \(z=q^{-2n-1}\) are canceled by those of \((z^{-r}q^r;q^{2r})_\infty\) and \((z^rq^r;q^{2r})_\infty\), respectively.
\\ [7pt]
   {\ $(7)$\ } Setting $(\lambda,\eta,\alpha_1)=(1,2,1)$  in
   \eqref{eq-B-conj-odd} and \eqref{eq-B-conj-even} respectively gives
  the multilateral extension of the Andrews' generalization of G\"{o}llnitz–Gordon identities \eqref{eq-1.14} and the multilateral extension of the Bressoud's generalization of G\"{o}llnitz–Gordon identities \eqref{eq-B-G-G-even}. The factors in \eqref{eq-1.14} cancel in the same way as in $(5)$. 
In \eqref{eq-B-G-G-even}, setting $\eta=2$ gives
$z=q^{4N}$ and $\sqrt{z}=q^{2N}$.
As in $(2)$, all terms with $k_{r-1}<-N$ vanish.
For these values of $z$, neither $(q^2/z;q^4)_\infty$
nor $(zq^2;q^2)_\infty$ in the denominator on the
right-hand side vanishes.
\end{rem}

\begin{thm}[A multilateral extension of the Andrews-Gordon identities]\label{thm-A-G}\cite[Theorem 4.6.]{Schlosser-2023}
    We have for $r \ge 2$ and $1 \le i \le r$ the following multilateral summations:
\begin{align}
&\sum_{\boldsymbol{k}\in\Lambda^{(r-1)}}
\frac{q^{\sum_{j=1}^{r-1} k_j^2+\sum_{j=i}^{r-1} k_j} z^{2\sum_{j=1}^{r-1} k_j}}
{(zq; q)_{k_{r-1}} \prod_{j=1}^{r-2}(q; q)_{k_j - k_{j+1}}}= \frac{(1/z; q)_{\infty}}{(1/z^2, z^2 q; q)_{\infty}} (q^{2r+1}; q^{2r+1})_{\infty}\notag\\
&\quad\times \Big[(z^{2r+1} q^{2r+1-i}, z^{-2r-1} q^{i}; q^{2r+1})_{\infty}
+ z^{2i-1-2r}\,(z^{2r+1} q^{i}, z^{-2r-1} q^{2r+1-i}; q^{2r+1})_{\infty}\Big],
\label{eq-A-G}
\end{align}
for complex $z\neq0$ such that $z \notin \{q^{-1}, q^{-2}, \dots\}$.
\end{thm}

\begin{thm}[A multilateral extension of the Bressoud-Gordon identities]\label{thm-B-G}
Let $0<|q|<1$, let $r\ge2$ and $1\le i\le r$ be integers,
and put $z=q^{2N}$, where $N\in\mathbb Z_{\ge0}$.
Then
\begin{align}
&\sum_{\mathbf{k}\in\Lambda^{(r-1)}}
\frac{
z^{\sum_{j=1}^{r-1}k_j}
q^{\sum_{j=1}^{r-1}k_j^2+\sum_{j=i}^{r-1}k_j}
}{
(zq^2;q^2)_{k_{r-1}}
\prod_{j=1}^{r-2}(q;q)_{k_j-k_{j+1}}
}
=
\frac{(q;q^2)_\infty(q^{2r};q^{2r})_\infty}
{2(q/z;q^2)_\infty(zq;q)_\infty}\notag\\
&\quad\times\Bigl[
(z^rq^{2r-i},z^{-r}q^i;q^{2r})_\infty
+z^{i-r}
(z^rq^i,z^{-r}q^{2r-i};q^{2r})_\infty
\Bigr].
\label{eq-B-G}
\end{align}
\end{thm}

\begin{thm}\cite[Theorem 4.10]{Schlosser-2023}\label{thm-1.4}
    Let $0<|q|<1$ and let $r\ge2$ be an integer. Then
\begin{align}
\sum_{\boldsymbol{k}\in\Lambda^{(r-1)}}
\frac{q^{\sum_{j=1}^{r-1} k_j^2}\, z^{\sum_{j=1}^{r-1} k_j}}
{(zq^2; q^2)_{k_{r-1}}\prod_{j=1}^{r-2}(q; q)_{k_j-k_{j+1}}}
=
\frac{(q; q^2)_\infty\,(z^r q^r,\, z^{-r} q^r,\, q^{2r}; q^{2r})_\infty}
{(zq; q)_\infty\,(q/z; q^2)_\infty},
\label{eq-1.10}
\end{align}
for complex $z\neq0$ such that $z \notin \{q^{-2}, q^{-4}, q^{-6},\dots\}$.
\end{thm}

\begin{rem}
  {\rm (1)} In the limit $z\rightarrow 1$, \eqref{eq-A-G} and  \eqref{eq-B-G} reduce to the Andrews-Gordon identities \eqref{eq-m1-A-G-identity} and the Bressoud-Gordon identities \eqref{eq-B-G-id}, respectively.\\ [3pt]
   {\rm (2)}  For \(i=r\), Theorem 1.5 agrees with Theorem 1.6 at \(z=q^{2N}\), \(N\in\mathbb Z_{\ge0}\).
\end{rem}

\begin{thm}[A multilateral extension of the Andrews' generalization of G\"{o}llnitz–Gordon identities]\label{thm-B-G-G-odd}\cite[Theorem 4.8.]{Schlosser-2023}
    We have for $r \ge 2$ and $1 \le i \le r$ the following multilateral summations:
\begin{align}
&\sum_{\boldsymbol{k}\in\Lambda^{(r-1)}}
\frac{(-q^{1-2k_1}/z; q^2)_{k_1}\,q^{2\sum_{j=1}^{r-1}k_j^2+2\sum_{j=i}^{r-1}k_j}}{(zq^2; q^2)_{k_{r-1}}\prod_{j=1}^{r-2}(q^2; q^2)_{k_j-k_{j+1}}}z^{2\sum_{j=1}^{r-1}k_j}=\frac{(-zq, 1/z; q^2)_\infty}{(z^2q^2, 1/z^2; q^2)_\infty}(q^{4r}; q^{4r})_\infty \notag \\
&\quad\times
\Big[
(z^{2r}q^{4r+1-2i},\, z^{-2r}q^{2i-1}; q^{4r})_\infty
+ z^{2i-1-2r}
(z^{2r}q^{2i-1},\, z^{-2r}q^{4r+1-2i}; q^{4r})_\infty
\Big],
\label{eq-1.14}
\end{align}
for complex $z\neq0$ such that $z \notin \{q^{-2}, q^{-4}, q^{-6},\dots\} \cup \{-q,-q^3,-q^5,\dots\}$.
\end{thm}

\begin{thm}[A multilateral extension of the Bressoud's generalization of G\"{o}llnitz–Gordon identities]\label{thm-B-G-G-even}
Let $0<|q|<1$, $r\ge2$, $1\le i\le r$, and
$z=q^{4N}$ for some $N\in\mathbb Z_{\ge0}$.
Choose $\sqrt{z}=q^{2N}$, we have the following multilateral summation:
\begin{align}
&\sum_{\boldsymbol{k}\in\Lambda^{(r-1)}}
\frac{
(-q^{1-2k_1}/\sqrt{z};q^2)_{k_1}
q^{2\sum_{j=1}^{r-1}k_j^2
+2\sum_{j=i}^{r-1}k_j}
z^{\sum_{j=1}^{r-1}k_j}
}{
(zq^4;q^4)_{k_{r-1}}
\prod_{j=1}^{r-2}(q^2;q^2)_{k_j-k_{j+1}}
}
\notag\\[5pt]
&\quad=
\frac{
(q^2;q^4)_\infty
(-\sqrt{z}q;q^2)_\infty
(q^{4r-2};q^{4r-2})_\infty
}{
2(q^2/z;q^4)_\infty
(zq^2;q^2)_\infty
}
\notag\\
&\qquad\quad\times
\Big[
\bigl(
(\sqrt{z})^{2r-1}q^{4r-2i-1},
(\sqrt{z})^{-(2r-1)}q^{2i-1};
q^{4r-2}
\bigr)_\infty
\notag\\
&\hspace{40mm}
+z^{i-r}
\bigl(
(\sqrt{z})^{2r-1}q^{2i-1},
(\sqrt{z})^{-(2r-1)}q^{4r-2i-1};
q^{4r-2}
\bigr)_\infty
\Big].
\label{eq-B-G-G-even}
\end{align}
In particular, $(zq^4;q^4)_k^{-1}=0$ for $k<-N$.
\end{thm}

\begin{rem}
    Taking the limit $z\rightarrow 1$ in \eqref{eq-1.14} and 
    \eqref{eq-B-G-G-even} yields \eqref{eq-B-G-G-identity} with $j=1$ and $j=0$, respectively.
\end{rem}


The paper is organized as follows. In Section $2$, we review some relevant results on the Bailey machinery from a bilateral point of view and prove some bilateral Bailey pairs. 
Section $3$ is devoted to proving Theorems \ref{thm-B-conj-odd} and \ref{thm-B-conj-even}  that generalize Bressoud's identity for $j=1$ and $j=0$. These two theorems imply Theorems \ref{thm-A-G}--\ref{thm-1.4} and Theorems \ref{thm-B-G-G-odd}--\ref{thm-B-G-G-even}.

\section{Preliminaries} 

In this section,
we aim to present the following results that will be used in the proofs of the theorems.

First, we need the Jacobi triple product \cite[(II.28))]{Gasper-2004}
    \begin{align}
        \sum_{n\in\mathbb Z} (-1)^n z^n q^{\binom{n}{2}} = (q,z,q/z;q)_\infty,\quad 0<|q|<1,\ z\neq 0.\label{Jacobi triple product}
    \end{align}
    
In \cite{Bailey-1948}, Bailey stated the Bailey transform  and mentioned an important application of the Bailey transform in \cite[Section 4]{Bailey-1948}. Andrews\cite{Andrews-1984} discovered 
that the result could be used to produce new Bailey pairs from existing Bailey pairs and gave the following Bailey lemma.

\begin{thm}[Bailey lemma]\cite{Andrews-1984}\label{thm-3.3}
If $\beta_n(a;q)$ and $\alpha_n(a;q)$ form a Bailey pair, that is
\begingroup
\begin{align}
\label{bailey-1}
\beta_n&=\sum_{r=0}^{n}\frac{\alpha_r}{(q;q)_{n-r}(aq;q)_{n+r}}, 
\end{align}
\endgroup
then $\beta'_n(a;q)$ and $\alpha'_n(a;q)$ also form a Bailey pair, where
\begingroup\allowdisplaybreaks[0]
\begin{align}
\alpha_r'&=\frac{(\rho_1;q)_r(\rho_2;q)_r}{(aq/\rho_1;q)_r(aq/\rho_2;q)_r}\left(\frac{aq}{\rho_1\rho_2}\right)^r\alpha_r,
\label{bailey-3} \\[8pt]
\label{bailey-4}
\beta_n'&=\sum_{j=0}^{n}\frac{(\rho_1;q)_j(\rho_2;q)_j(aq/\rho_1\rho_2;q)_{n-j}}
{(q;q)_{n-j}(aq/\rho_1;q)_n(aq/\rho_2;q)_n}\left(\frac{aq}{\rho_1\rho_2}\right)^j\beta_j. 
\end{align}
\endgroup
\end{thm}


In \cite{Berkovich-McCoy-Schilling-1996}, Berkovich, McCoy and Schilling
extended the definition of a Bailey pair to define a bilateral Bailey pair \((\alpha_n,\beta_n)\) 
relative to \(a\) by the relation
\begin{align}
\beta_n&=\sum_{j\leq n}\frac{\alpha_j}{(q;q)_{n-j}(aq;q)_{n+j}},\quad\forall n\in\mathbb{Z}.\label{defi-bilateral Bailey pair}
\end{align}
Analogous to the Bailey lemma,  Berkovich, McCoy and Schilling gave the bilateral Bailey lemma below.
\begin{thm}[Bilateral Bailey lemma]\cite[Eq. (92)]{Berkovich-McCoy-Schilling-1996}\label{thm-bilateral Bailey lemma}
    If \((\alpha_n,\beta_n)\) is a bilateral Bailey pair relative to \(a\), then \((\alpha_n',\beta_n')\) is also  a bilateral Bailey pair, where
    \begingroup
\begin{align*}
\alpha_n'&=\frac{(\rho,\sigma;q)_n(aq/\rho\sigma)^n}{(aq/\rho,aq/\sigma;q)_n}\alpha_n,\\\beta_n'&=\sum_{j\leq n}\frac{(\rho,\sigma;q)_j(aq/\rho\sigma;q)_{n-j}(aq/\rho\sigma)^j}{(q;q)_{n-j}(aq/\rho,aq/\sigma;q)_n}\beta_j,
\end{align*}
\endgroup
    subject to convergence conditions on the sequences \(\alpha_n\) and \(\beta_n\), which make the relevant infinite series absolutely convergent.
\end{thm}


\begin{lem}\cite[Eq. (1.5)]{Dousse-2025}
$(\alpha_n,\beta_n)$ is a bilateral Bailey pair
relative to $a$ if and only if
\begin{align}
\alpha_n
&=\frac{1-aq^{2n}}{1-a}
\sum_{j\le n}
\frac{(a;q)_{n+j}}{(q;q)_{n-j}}
(-1)^{n-j}q^{\binom{n-j}{2}}\beta_j,
\qquad n\in\mathbb Z.
\label{eq-inversion}
\end{align}
\end{lem}

Let \(\rho,\sigma\rightarrow\infty\) in Theorem \ref{thm-bilateral Bailey lemma},
\begin{lem}\label{lem-bilateral Vailey lemma-rho,sigma,infty}
    If \((\alpha_n,\beta_n)\) is a bilateral Bailey pair relative to \(a\), then so is \((\alpha_n',\beta_n')\), where
    \begin{align}
        \alpha_n'(a,q)=a^nq^{n^2}\alpha_n(a,q),\quad\beta_n'(a,q)=\sum_{r=-\infty}^n\frac{a^rq^{r^2}}{(q;q)_{n-r}}\beta_r(a,q).
    \end{align}
\end{lem}
Taking \(\sigma\rightarrow\infty\) in Theorem \ref{thm-bilateral Bailey lemma} gives
\begin{lem}\label{lem-bilateral Bailey lemma-sigma,infty}
    If \((\alpha_n,\beta_n)\) is a bilateral Bailey pair relative to \(a\), then so is \((\alpha_n',\beta_n')\), where
\begin{align}
\alpha_n'(a,q)&=\frac{(\rho;q)_n(-1)^na^n\rho^{-n}q^{n+1\choose2}}{(aq/\rho;q)_n}\alpha_n(a,q), \notag \\[5pt]
\beta_n'(a,q)&=\sum_{r=-\infty}^n\frac{(\rho;q)_r(-1)^ra^r\rho^{-r}q^{r+1\choose2}}{(aq/\rho;q)_n(q;q)_{n-r}}\beta_r(a,q),
\label{eq-rho1->infty}
\end{align}
subject to convergence conditions on the sequences \(\alpha_n\) and \(\beta_n\), which make the relevant infinite series absolutely convergent.
\end{lem}
Let \(\rho=-zq^{\alpha_s}\) in Lemma \ref{lem-bilateral Bailey lemma-sigma,infty}, we get
\begin{coro}\label{coro-4.2}
Let $a,z\neq0$ and $0<|q^\eta|<1$.
If $(\alpha_n,\beta_n)$ is a bilateral Bailey pair
relative to $a$ with base $q^\eta$, then so is
$(\alpha_n',\beta_n')$, where
\begin{align}
    \alpha_n'(a,q^\eta)
    &=
    \frac{(-zq^{\alpha_s};q^\eta)_n}
         {(-aq^{\eta-\alpha_s}/z;q^\eta)_n}
    \left(\frac{a}{z}\right)^n
    q^{\eta\binom{n+1}{2}-\alpha_s n}
    \alpha_n(a,q^\eta),
    \notag\\
    \beta_n'(a,q^\eta)
    &=
    \frac{1}{(-aq^{\eta-\alpha_s}/z;q^\eta)_n}
    \sum_{j=-\infty}^{n}
    \frac{(-zq^{\alpha_s};q^\eta)_j
          (a/z)^j
          q^{\eta\binom{j+1}{2}-\alpha_s j}}
         {(q^\eta;q^\eta)_{n-j}}
    \beta_j(a,q^\eta).
\end{align}
Here $n\in\mathbb Z$, \(-zq^{\alpha_s}\notin \left(q^\eta\right)^\mathbb{Z},-aq^{\eta-\alpha_s}/z\notin \left(q^\eta\right)^\mathbb{Z},1\leq s\leq\lambda,\) and the parameters and sequences
are assumed to be such that all expressions are well defined
and the relevant infinite series converge absolutely.
\end{coro}
Taking $\rho=-\sqrt{z}\,q^{\alpha_s}$ in
Lemma~\ref{lem-bilateral Bailey lemma-sigma,infty}
gives the following corollary.

\begin{coro}\label{coro-4.4}
Let $a,z\neq0$ and $0<|q^\eta|<1$, and fix a square root
$\sqrt{z}$.
If $(\alpha_n,\beta_n)$ is a bilateral Bailey pair
relative to $a$ with base $q^\eta$, then so is
$(\alpha_n',\beta_n')$, where
\begin{align}
    \alpha_n'(a,q^\eta)
    &=
    \frac{(-\sqrt{z}\,q^{\alpha_s};q^\eta)_n}
         {(-aq^{\eta-\alpha_s}/\sqrt{z};q^\eta)_n}
    \left(\frac{a}{\sqrt{z}}\right)^n
    q^{\eta\binom{n+1}{2}-\alpha_s n}
    \alpha_n(a,q^\eta),
    \notag\\
    \beta_n'(a,q^\eta)
    &=
    \frac{1}
         {(-aq^{\eta-\alpha_s}/\sqrt{z};q^\eta)_n}
    \sum_{j=-\infty}^{n}
    \frac{(-\sqrt{z}\,q^{\alpha_s};q^\eta)_j
          (a/\sqrt{z})^j
          q^{\eta\binom{j+1}{2}-\alpha_s j}}
         {(q^\eta;q^\eta)_{n-j}}
    \beta_j(a,q^\eta).
\end{align}
Here $n\in\mathbb Z$, \(-\sqrt{z}q^{\alpha_s},-aq^{\eta-\alpha_s}/\sqrt{z}\notin \left(q^\eta\right)^\mathbb{Z},1\leq s\leq\lambda,\) and the parameters and sequences
are assumed to be such that all expressions are well defined
and the relevant infinite series converge absolutely.
\end{coro}
\begin{lem}\cite[Lemma 1.9]{Dousse-2025}\label{lem-2.4}
    If \((\alpha_n,\beta_n)\) is a bilateral Bailey pair relative to \(a\), then \((\alpha_n',\beta_n')\) is a bilateral Bailey pair relative to \(a/q\), where
\begin{align}
\alpha_n'&=(1-a)\left(\frac{\alpha_n}{1-aq^{2n}}-\frac{aq^{2n-2}\alpha_{n-1}}{1-aq^{2n-2}}\right),\quad\beta_n'=\beta_n,
    \label{eq-bilateral-parameter-shift}
\end{align}
    subject to convergence conditions on the sequences \(\alpha_n\) and \(\beta_n\), which make the relevant infinite series absolutely convergent.
\end{lem}

\begin{prop}\label{prop-4.1}
    Let $ A>\frac{1}{2}$, $z \neq 0$ and $z^2 \notin q^{\mathbb Z}=\{q^j|j \in \mathbb{Z}\}$. Let $C$ be independent of the sequence index.
Suppose that $(\alpha_n, \beta_n)$ is a bilateral Bailey pair relative to $z^2$, where
\begin{align}\label{eq-(8)}
    \alpha_n = C(-1)^n z^{2An-1} q^{An^2-(A-1)n}\big(1 + z^{2A-2} q^{2(A-1)n}\big).
\end{align}
Then $(\alpha_n', \beta_n')$ is a bilateral Bailey pair relative to the same parameter $z^2$, where
\begin{align}
    \alpha_n' &= C(-1)^n z^{2An-1} q^{An^2-An}\big(1 + z^{2A} q^{2An}\big),\label{eq-(9)}\\ 
\beta_n' &= z^2 q^n \beta_n.\label{eq-(10)}
\end{align}
\end{prop}

\begin{proof}
    If $C=0$, both pair relations are zero. Assume that $C\not=0$, and fix $n\in {\mathbb Z}$.
For $s\leq n$, let
\begin{align}\label{eq-(11)}
    a_{s}=\frac{(-1)^{s}z^{2As-1}q^{As(s-1)}}{(q;q)_{n-s}(z^{2}q;q)_{n+s}}.
\end{align}
For $s<n$, we have 
\begin{align}\label{eq-(12)}
    \frac{a_{s+1}}{a_{s}}=-z^{2A}q^{2As}\frac{1-q^{n-s}}{1-z^{2}q^{n+s+1}}.
\end{align}
Equivalently, 
\begin{align}\label{eq-(13)}
    a_{s}z^{2A}q^{2As}(1-q^{n-s})=-a_{s+1}(1-z^{2}q^{n+s+1}).
\end{align}
From \eqref{eq-(8)}, \eqref{eq-(9)} and \eqref{eq-(11)},  we have
\begin{align*}
    \beta_{n}(z^2,q)&=\sum _{s\leq n}\frac{\alpha_s(z^2,q)}{(z^2q;q)_{n+s}(q;q)_{n-s}}=C\sum_{s\leq n}q^{s}a_{s}(1+z^{2A-2}q^{2(A-1)s}),\\[5pt] \text{and }
   \sum _{s\leq n} &\frac{\alpha_s'(z^2,q)}{(z^2q;q)_{n+s}(q;q)_{n-s}}=C \sum_{s \le n} a_s (1 + z^{2A} q^{2As}).
\end{align*}
Taking  \eqref{eq-(10)} into account, it remains to prove
\begin{align}
S &= \sum_{s \le n} a_s \left[ 1 + z^{2A} q^{2As} - z^2 q^{n+s}(1 + z^{2A-2} q^{2(A-1)s}) \right] \notag \\
  &= \sum_{s \le n} a_s \left[ (1 - z^2 q^{n+s}) + z^{2A} q^{2As}(1 - q^{n-s}) \right]=0. \label{eq-(14)}
\end{align}

At \(s = n\), the second term in the brackets of \eqref{eq-(14)} vanishes, because \(1 - q^{n-s} = 0\). By computation, we obtain that
\(|a_{-k}|\) is bounded by \(|q|^{(A-\frac12)k^2}\)
times a factor that grows at most exponentially in \(k\).

The factors appearing in \eqref{eq-(14)} contribute at most exponential growth in \(k\). Hence both component sums converge absolutely, and
\begin{equation}\label{eq-(15)}
a_L(1 - z^2 q^{n+L}) \longrightarrow 0 \qquad (L \to -\infty), 
\end{equation}
since \(A - \frac{1}{2} > 0\).

For a finite integer \(L \le n\), define \(S_L\) by replacing \(s \le n\) in 
\eqref{eq-(14)} with \(L \le s \le n\). Using \eqref{eq-(13)} and then the change \(t = s + 1\), we obtain
\begin{align}
S_L &= \sum_{s=L}^{n} a_s(1 - z^2q^{n+s}) + \sum_{s=L}^{n-1} a_s z^{2A}q^{2As}(1 - q^{n-s}) \notag \\
&= \sum_{s=L}^{n} a_s(1 - z^2q^{n+s}) - \sum_{s=L}^{n-1} a_{s+1}(1 - z^2q^{n+s+1}) \notag \\
&= \sum_{s=L}^{n} a_s(1 - z^2q^{n+s}) - \sum_{t=L+1}^{n} a_t(1 - z^2q^{n+t}) \notag \\
&= a_L(1 - z^2q^{n+L}). \label{eq-(16)}
\end{align}

Letting \(L \to -\infty\) and using \eqref{eq-(15)} gives \(S = 0\).
\end{proof}

\begin{prop}\label{prop-4.2}
    Let $A > \frac12$, $z \neq 0$, and $z \notin q^{\mathbb Z}=\{q^j|j \in \mathbb{Z}\}$. Let $D$ be independent of the sequence index.
Suppose that $(\alpha_n, \beta_n)$ is a bilateral Bailey pair relative to $z$, where
\begin{align}\label{eq-(19)}
    \alpha_n = \frac{D}{2}(-1)^n z^{An} q^{An^2-(A-1)n}\big(1 + z^{A-1} q^{2(A-1)n}\big). 
\end{align}

Then $(\widehat\alpha_n, \widehat\beta_n)$ is a bilateral Bailey pair relative to the same parameter $z$, where
\begin{align}\label{eq-(20)}
    \widehat\alpha_n &= \frac{D}{2}(-1)^n z^{An} q^{An^2-An}\big(1 + z^{A} q^{2An}\big), \\
\widehat\beta_n &= z q^n \beta_n. \label{eq-(21)}
\end{align}

The formulas also hold for $z=q^{2N}$,
$N\in\mathbb Z_{\ge0}$, by continuation, with
compatible powers and reciprocal $q$-shifted factorials
interpreted accordingly. In this case,
\[
\beta_n=\widehat\beta_n=0\qquad(n<-N),
\]
so all subsequent Bailey-chain sums are finite.
\end{prop}

\begin{proof}
    The case \(D = 0\) is immediate. Assume that \(D \neq 0\), and fix \(n \in \mathbb{Z}\). 
For $s\leq n$, let
\begin{equation}\label{eq-(22)}
d_s = \frac{(-1)^s z^{As} q^{As(s-1)}}{(q; q)_{n-s}(zq; q)_{n+s}}. 
\end{equation}
For $s<n$, we have 
\begin{equation}\label{eq-(23)}
\frac{d_{s+1}}{d_{s}}=-z^{A}q^{2As}\frac{1-q^{n-s}}{1-zq^{n+s+1}},
\end{equation}
and hence
\[d_{s}z^{A}q^{2As}(1-q^{n-s})=-d_{s+1}(1-zq^{n+s+1}).\]
From \eqref{eq-(19)}, \eqref{eq-(20)} and \eqref{eq-(22)},  we have
\begin{align*}
    \beta_{n}(z,q)&=\sum _{s\leq n}\frac{\alpha_s(z,q)}{(zq;q)_{n+s}(q;q)_{n-s}}=\frac{D}{2}\sum_{s\leq n}q^{s}d_{s}(1+z^{A-1}q^{2(A-1)s}),\\[5pt]
    \text{and } &\sum _{s\leq n}\frac{\widehat\alpha_s(z,q)}{(zq;q)_{n+s}(q;q)_{n-s}}=\frac{D}{2}\sum_{s \le n} d_s (1 + z^{A} q^{2As}).
\end{align*}
Taking \eqref{eq-(21)} into consider, it remains to prove
\begin{align}
S &= \sum_{s \le n} d_s \left[ 1 + z^A q^{2As} - z q^{n+s}(1 + z^{A-1} q^{2(A-1)s}) \right] \notag \\
  &= \sum_{s \le n} d_s \left[ (1 - z q^{n+s}) + z^A q^{2As}(1 - q^{n-s}) \right]=0. \label{eq-(24)}
\end{align}

When $s=n$, the second term in the brackets above is zero. For a finite $L\leq n$, use \eqref{eq-(23)} and then put $t=s+1$, we obtain
\begin{align}
S_{L}&=\sum_{s=L}^{n}d_{s}(1-zq^{n+s})+\sum_{s=L}^{n-1}d_{s}z^{A}q^{2As}(1-q^{n-s})\notag\\
&=\sum_{s=L}^{n}d_{s}(1-zq^{n+s})-\sum_{s=L}^{n-1}d_{s+1}(1-zq^{n+s+1})\notag\\
&=\sum_{s=L}^{n}d_{s}(1-zq^{n+s})-\sum_{t=L+1}^{n}d_{t}(1-zq^{n+t})\notag\\
&=d_{L}(1-zq^{n+L}).\label{eq-(25)}
\end{align}

All additional factors in \eqref{eq-(24)} have at most exponential growth as \(r \to \infty\). Since \(A > \frac{1}{2}\), the two component sums converge absolutely and \(d_L(1 - zq^{n+L}) \to 0\) as \(L \to -\infty\). The same estimate proves absolute convergence of both Bailey sums. Letting \(L \to -\infty\) in \eqref{eq-(25)} therefore gives \(S = 0\).
\end{proof}

\begin{lem}\label{lem-2.5}
    For \(n\in\mathbb{Z},(\alpha_n,\beta_n)\) is a bilateral Bailey pair relative to \(z^2q\), where
    \begin{align*}
        &\alpha_n(z^2q,q)=\frac{(1/z;q)_\infty}{(1-z^2q)(1/z^2;q)_\infty}(-1)^nz^{3n}q^{(3n^2+n)/2}(1-z^2q^{2n+1}),\notag\\
        &\beta_n(z^2q,q)=\frac{1}{(zq;q)_n},
   \end{align*}
   for complex $z$ such that \(z\neq0\) and $z^2\notin q^\mathbb{Z}$.
\end{lem}
\begin{proof}
    Let \[\beta_n(z^2q,q)=\frac{1}{(zq;q)_n},\]
   where \(z\ne0\) and \(z^2\notin q^{\mathbb Z}\).
    We need the following integer-shift formulas:
    \begin{align}
        &\frac{(z;q)_{2n-k}}{(z;q)_{2n}}=\frac{(-z)^{-k}q^{-2nk+k(k+1)/2}}{(q^{1-2n}/z;q)_k},\label{eq-2.4}\\
        &\frac{(zq;q)_n}{(zq;q)_{n-k}}=(-zq)^kq^{nk-k(k+1)/2}(q^{-n}/z )_k,\label{eq-2.5}\\[3pt]
        &(q^{-n}/z; q)_n = (-1)^n z^{-n} q^{-n(n+1)/2} (zq; q)_n, \label{eq-2.6}\\[5pt]
&(q^{-2n}/z^2; q)_{2n} = z^{-4n} q^{-n(2n+1)} (z^2 q; q)_{2n}.\label{eq-2.7}
   \end{align}
    Applying \(\beta_n\) into \eqref{eq-inversion} with $a=z^2q$, we get
    \begin{align*}
    \alpha_n(z^2q,q)&=\frac{1-z^2q^{2n+1}}{1-z^2q}\sum_{j\leq n}\frac{(z^2q;q)_{n+j}}{(q;q)_{n-j}(zq;q)_j}(-1)^{n-j}q^{n-j\choose 2}\\[5pt]
        &\overset{j=n-k}{=}\frac{1-z^2q^{2n+1}}{1-z^2q}\sum_{k\geq0}\frac{(z^2q;q)_{2n-k}}{(q;q)_k(zq;q)_{n-k}}(-1)^kq^{k\choose 2}\\[5pt]
       &\overset{\eqref{eq-2.4},\eqref{eq-2.5}}{=}\frac{(1-z^2q^{2n+1})(z^2q;q)_{2n}}{(1-z^2q)(zq;q)_n}\sum_{k\geq0}\frac{(q^{-n}/z;q)_k}{(q,q^{-2n}/z^2;q)_k}(-1)^kq^{{k\choose 2}-nk}/z^k\\[5pt]
        &\overset{t=q^{-n}/z}{=}\frac{(1-z^2q^{2n+1})(z^2q;q)_{2n}}{(1-z^2q)(zq;q)_n}\sum_{k\geq0}\frac{(t;q)_k}{(q,t^2;q)_k}(-1)^kq^{k\choose 2}t^k\\[5pt]
        &\overset{**}{=}\frac{(1-z^2q^{2n+1})(z^2q;q)_{2n}}{(1-z^2q)(zq;q)_n}\frac{(t;q)_\infty}{(t^2;q)_\infty}\\[5pt]
        &=\frac{(1-z^2q^{2n+1})(z^2q;q)_{2n}(q^{-n}/z;q)_\infty}{(1-z^2q)(zq;q)_n(q^{-2n}/z^2;q)_\infty}\\[5pt]
        &\overset{\eqref{eq-2.6},\eqref{eq-2.7}}{=}\frac{(1/z;q)_\infty}{(1-z^2q)(1/z^2;q)_\infty}(-1)^nz^{3n}q^{(3n^2+n)/2}(1-z^2q^{2n+1}).
    \end{align*}
    The equality with \(**\) refers to \cite[Eq. (1.5.2)]{Gasper-2004} by 
    \(n\rightarrow\infty,b=t,c=t^2.\)
\end{proof}
Applying the Lemma \ref{lem-2.4} to the bilateral Bailey pair above, we obtain
the following result.
\begin{lem}\label{lem-2.9}
    For \(n\in\mathbb{Z},(\alpha_n,\beta_n)\) is a bilateral Bailey pair relative to \(z^2\), where
    \begin{align}
        &\alpha_n(z^2,q)=(-1)^nz^{3n-1}q^{(3n^2-n)/2}(1+zq^n)\frac{(1/z;q)_\infty}{(1/z^2;q)_\infty},\notag\\
        &\beta_n(z^2,q)=\frac{1}{(zq;q)_n},\label{eq-2.9}
    \end{align}
    for complex $z$ such that \(z\neq0\) and $z^2\notin q^\mathbb{Z}$.
\end{lem}
\begin{lem}\label{lem-2.10}
    For \(n\in\mathbb{Z},z\neq0,0<|q|<1,(\alpha_n,\beta_n)\) is a bilateral Bailey pair relative to \(z\), where
    \begin{align}
        &\alpha_n(z,q)=(-1)^nz^nq^{n^2}\frac{(q;q^2)_\infty}{(q/z;q^2)_\infty},\quad\beta_n(z,q)=\frac{1}{(zq^2;q^2)_n},
    \end{align}
    for complex $z$ such that \(z\neq0\) and $z\notin\{\ldots,q^{-2},q^{-1},1,q,q^2,\ldots\}$.
    The formulas also hold for \(z=q^{2N}\), where \(N\in\mathbb Z_{\ge0}\), with reciprocal \(q\)-shifted factorials interpreted by continuation. In this case,
\[
\beta_{-m}=(-z)^m q^{-m(m-1)}(q^{-2N};q^2)_m,
\qquad m\ge0.
\]
Hence \(\beta_n=0\) for \(n<-N\).
\end{lem}
\begin{proof}
    We let
    \[\beta_n(z,q)=\frac{1}{(zq^2;q^2)_n},\]
    where  \(z\ne0\) and \(z\notin q^{\mathbb Z}\).
    We use the following integer-shift formulas:
    \begin{align}
        &\frac{(zq^2;q^2)_n}{(zq^2;q^2)_{n-k}}=(-z)^kq^{2nk-k(k-1)}(q^{-2n}/z;q^2)_k,\label{eq-2.14}\\[5pt]
&(q^{2-2n}/z;q^2)_\infty
=(q^2/z;q^2)_\infty
(-1)^nz^{-n}q^{-n^2+n}(z;q^2)_n,\label{eq-2.15}\\[5pt]
&(q^{1-2n}/z;q)_\infty
=(q/z;q)_\infty
z^{-2n}q^{-2n^2+n}(z;q)_{2n}.\label{eq-2.16}
    \end{align}
These integer-shift identities hold for every
$n\in\mathbb Z$ and $k\ge0$.

Substituting \(\beta_n\) into \eqref{eq-inversion} with $a=z$ and setting \(j=n-k\), we obtain
\begin{align*}
\alpha_n(z,q)
&=\frac{1-zq^{2n}}{1-z}
\sum_{j\le n}
\frac{(z;q)_{n+j}}
     {(q;q)_{n-j}(zq^2;q^2)_j}
(-1)^{n-j}q^{\binom{n-j}{2}}\\[5pt]
&=\frac{1-zq^{2n}}{1-z}
\sum_{k\ge0}
\frac{(z;q)_{2n-k}}
     {(q;q)_k(zq^2;q^2)_{n-k}}
(-1)^kq^{\binom{k}{2}}\\[5pt]
&\overset{\eqref{eq-2.4},\eqref{eq-2.14}}{=}\frac{(1-zq^{2n})(z;q)_{2n}}
        {(1-z)(zq^2;q^2)_n}
\sum_{k\ge0}
\frac{(q^{-2n}/z;q^2)_k}
     {(q,q^{1-2n}/z;q)_k}
(-q)^k\\[5pt]
&\overset{*}{=}\frac{(1-zq^{2n})(z;q)_{2n}(q^{2-2n}/z;q^2)_\infty}{(1-z)(zq^2;q^2)_n(q^{1-2n}/z;q)_\infty(-q;q)_\infty}\\[5pt]
&\overset{\eqref{eq-2.15},\eqref{eq-2.16}}{=}
(-1)^nz^nq^{n^2}
\frac{(q;q^2)_\infty}{(q/z;q^2)_\infty}.
\end{align*}
The equality with \(*\) refers to \cite[Eq. (1.5.1)]{Gasper-2004} by \(a=q^{-n}/\sqrt{z},b=-q^{-n}/\sqrt{z},c=q^{1-2n}/z\).

Fix \(n\) and consider the summand in the Bailey relation
\begin{align}\label{eq-temp}
\beta_n(z,q)=
\sum_{\ell\le n}
\frac{\alpha_\ell(z,q)}
     {(q;q)_{n-\ell}(zq;q)_{n+\ell}}.
\end{align}
If \(n+\ell=-m<0\), then
\[
\frac{1}{(zq;q)_{-m}}
=(zq^{1-m};q)_m
=\prod_{i=0}^{m-1}(1-zq^{-i}).
\]
This polynomial can be evaluated directly at \(z=q^{2N}\).
For \(m>2N\), it contains the zero factor \(1-zq^{-2N}\)
at this specialization. Thus every term in \eqref{eq-temp} with
\(\ell<-n-2N\) vanishes at \(z=q^{2N}\).

To justify taking the limit inside the sum, write
\[
(zq^{1-m};q)_m
=(-z)^m q^{-m(m-1)/2}(1/z;q)_m.
\]
The factors \((1/z;q)_m\) are uniformly bounded in \(m\)
for \(z\) near \(q^{2N}\), and \((q/z;q^2)_\infty\) in
the formula for \(\alpha_\ell(z,q)\) is nonzero there.
The factor \(q^{\ell^2}\) in \(\alpha_\ell(z,q)\) therefore
offsets the growth from \(q^{-m(m-1)/2}\). Since
\(m=-n-\ell\) and \(n\) is fixed, the absolute value of
the summand is bounded uniformly by
\[
|q|^{\ell^2/2}\exp\bigl(O(|\ell|+1)\bigr)
\qquad(\ell\to-\infty).
\]
This bound is summable. Dominated convergence gives the
Bailey relation at \(z=q^{2N}\), with the sum restricted
to \(-n-2N\le \ell\le n\).
\end{proof}

\section{Proofs of Theorems \ref{thm-B-conj-odd} and \ref{thm-B-conj-even}}

In this section, we give proofs of  Theorems \ref{thm-B-conj-odd} and \ref{thm-B-conj-even}  that generalize  Bressoud's identity for $j=1$ and $j=0$.

\begin{proof}[Proof of Theorem \ref{thm-B-conj-odd}]
We begin with the bilateral Bailey pair in Lemma \ref{lem-2.9}, replacing \(q\) by \(q^\eta:\)   
\begin{align}
        &\alpha_n^{(0)}(z^2,q^\eta)=(-1)^nz^{3n-1}q^{(3n^2-n)\eta/2}(1+zq^{ n\eta})\frac{(1/z;q^\eta)_\infty}{(1/z^2;q^\eta)_\infty},\notag\\
        &\beta_n^{(0)}(z^2,q^\eta)=\frac{1}{(zq^\eta;q^\eta)_n},\label{eq-4.8}
    \end{align}
    where \(n\in\mathbb Z\), \(0<|q^\eta|<1\),\(z\ne0\) and \(z^2\notin(q^\eta)^{\mathbb Z}\).\\
    Apply Proposition \ref{prop-4.1} to the bilateral Bailey pair \eqref{eq-4.8}, we get
\begin{align}
    \alpha^{(1)}_n(z^2,q^\eta)
    &=(-1)^n z^{3n-1}
      q^{(3n^2-3n)\eta/2}
      \bigl(1+z^3q^{3n\eta}\bigr)
      \frac{(1/z;q^\eta)_\infty}
           {(1/z^2;q^\eta)_\infty},
      \notag\\
    \beta^{(1)}_n(z^2,q^\eta)
    &=\frac{z^2q^{n\eta}}{(zq^\eta;q^\eta)_n}.\label{eq-4.9}
\end{align}
Applying Lemma \ref{lem-bilateral Vailey lemma-rho,sigma,infty} to the bilateral Bailey pair \eqref{eq-4.9}, we get
\begin{align}
    \alpha_n^{(2)}(z^2,q^\eta)
    &=(-1)^n z^{5n-1}
      q^{(5n^2-3n)\eta/2}
      \bigl(1+z^3q^{3n\eta}\bigr)
      \frac{(1/z;q^\eta)_\infty}
           {(1/z^2;q^\eta)_\infty},
      \notag\\
    \beta_n^{(2)}(z^2,q^\eta)
    &=z^2\sum_{k_{r-1}=-\infty}^{n}
      \frac{z^{2k_{r-1}}q^{\eta(k_{r-1}^2+k_{r-1})}}
           {(q^\eta;q^\eta)_{n-k_{r-1}}
            (zq^\eta;q^\eta)_{k_{r-1}}}.\label{eq-4.10}
\end{align}
Alternatively applying Proposition \ref{prop-4.1} and Lemma \ref{lem-bilateral Vailey lemma-rho,sigma,infty} to the bilateral Bailey pair \eqref{eq-4.10} \(r-i-1\) times, we get
\begin{align}
    \alpha_n^{(2r-2i)}(z^2,q^\eta)
    &=(-1)^n z^{(2r-2i+3)n-1}
      q^{\eta\bigl((2r-2i+3)n^2-(2r-2i+1)n\bigr)/2}
      \notag\\
    &\quad\times
      \bigl(1+z^{2r-2i+1}q^{(2r-2i+1)n\eta}\bigr)
      \frac{(1/z;q^\eta)_\infty}
           {(1/z^2;q^\eta)_\infty},
      \notag\\
    \beta_n^{(2r-2i)}(z^2,q^\eta)
    &=z^{2(r-i)}
      \sum_{n\ge k_i\ge k_{i+1}\ge\cdots\ge k_{r-1}}
      \frac{
        z^{2\sum_{j=i}^{r-1}k_j}
        q^{\eta\sum_{j=i}^{r-1}(k_j^2+k_j)}
      }{
        (q^\eta;q^\eta)_{n-k_i}
        \prod_{j=i+1}^{r-1}
        (q^\eta;q^\eta)_{k_{j-1}-k_j}
        \,(zq^\eta;q^\eta)_{k_{r-1}}
      }.\label{eq-4.11}
\end{align}
Applying Lemma \ref{lem-bilateral Vailey lemma-rho,sigma,infty} to the bilateral Bailey pair \eqref{eq-4.11} \(i-\lambda-1\) times, we get
\begin{align}
    \alpha_n^{(2r-i-\lambda-1)}(z^2,q^\eta)
    &=(-1)^n z^{(2r-2\lambda+1)n-1}
      q^{\eta\bigl((2r-2\lambda+1)n^2
                   -(2r-2i+1)n\bigr)/2}
      \notag\\
    &\quad\times
      \bigl(1+z^{2r-2i+1}q^{(2r-2i+1)n\eta}\bigr)
      \frac{(1/z;q^\eta)_\infty}
           {(1/z^2;q^\eta)_\infty},
      \notag\\
    \beta_n^{(2r-i-\lambda-1)}(z^2,q^\eta)
    &=z^{2(r-i)}
      \sum_{n\ge k_{\lambda+1}\ge\cdots\ge k_{r-1}}
      \frac{
        z^{2\sum_{j=\lambda+1}^{r-1}k_j}
        q^{\eta\left(
          \sum_{j=\lambda+1}^{r-1}k_j^2
          +\sum_{j=i}^{r-1}k_j
        \right)}
      }{
        (q^\eta;q^\eta)_{n-k_{\lambda+1}}
        \prod_{j=\lambda+2}^{r-1}
        (q^\eta;q^\eta)_{k_{j-1}-k_j}
        \,(zq^\eta;q^\eta)_{k_{r-1}}
      }.\label{eq-4.12}
\end{align}
Since \(\eta-\alpha_s=\alpha_{\lambda+1-s}\), the hypotheses
exclude both \(-zq^{\alpha_s}\) and \(-zq^{\eta-\alpha_s}\)
from \((q^\eta)^{\mathbb Z}\). Thus the shifted factorials
in Corollary~\ref{coro-4.2} are well defined and nonzero
at every integer index.
Applying Corollary \ref{coro-4.2} to the bilateral Bailey pair \eqref{eq-4.12} and letting \(s=\lambda,\) we get
\begin{align}
    \alpha_n^{(2r-i-\lambda)}(z^2,q^\eta)
    &=(-1)^n z^{(2r-2\lambda+2)n-1}
      q^{\eta\left((r-\lambda+1)n^2-(r-i)n\right)
         -\alpha_\lambda n}
      \notag\\
    &\quad\times
      \bigl(1+z^{2r-2i+1}
                 q^{(2r-2i+1)n\eta}\bigr)
      \frac{(-zq^{\alpha_\lambda};q^\eta)_n}
           {(-zq^{\eta-\alpha_\lambda};q^\eta)_n}
      \frac{(1/z;q^\eta)_\infty}
           {(1/z^2;q^\eta)_\infty},
      \notag\\
    \beta_n^{(2r-i-\lambda)}(z^2,q^\eta)
    &=z^{2(r-i)}
      \sum_{n\ge k_\lambda\ge\cdots\ge k_{r-1}}
      \frac{
        z^{k_\lambda+
           2\sum_{j=\lambda+1}^{r-1}k_j}
        q^{\eta\left(
    \binom{k_\lambda+1}{2}
    +\sum_{j=\lambda+1}^{r-1}k_j^2
    +\sum_{j=i}^{r-1}k_j
\right)
-\alpha_\lambda k_\lambda}
      }{
        (q^\eta;q^\eta)_{n-k_\lambda}
        \prod_{j=\lambda+1}^{r-1}
        (q^\eta;q^\eta)_{k_{j-1}-k_j}
        \,(zq^\eta;q^\eta)_{k_{r-1}}
      }\notag\\
      &\qquad\times\frac{(-zq^{\alpha_\lambda};q^\eta)_{k_\lambda}}{(-zq^{\eta-\alpha_\lambda};q^\eta)_n}.
\end{align}
Similarly, applying Corollary \ref{coro-4.2} $\lambda-1$ times with $s=\lambda-1, \lambda-2,\cdots,1$, we obtain
\begin{align}
    \alpha_n^{(2r-i-1)}(z^2,q^\eta)
    &=(-1)^n z^{(2r-\lambda+1)n-1}
      q^{\frac{\eta}{2}
         \left((2r-\lambda+1)n^2
               -(2r-2i-\lambda+1)n\right)
         -n\sum_{s=1}^{\lambda}\alpha_s}
      \notag\\
    &\quad\times
      \bigl(1+z^{2r-2i+1}
                 q^{(2r-2i+1)n\eta}\bigr)
      \prod_{s=1}^{\lambda}
      \frac{(-zq^{\alpha_s};q^\eta)_n}
           {(-zq^{\eta-\alpha_s};q^\eta)_n}
      \frac{(1/z;q^\eta)_\infty}
           {(1/z^2;q^\eta)_\infty},
      \notag\\
    \beta_n^{(2r-i-1)}(z^2,q^\eta)
    &=z^{2(r-i)}
      \sum_{n\ge k_1\ge\cdots\ge k_{r-1}}
      \frac{
        z^{\sum_{s=1}^{\lambda}k_s
           +2\sum_{j=\lambda+1}^{r-1}k_j}
        q^{\eta\left(
    \sum_{s=1}^{\lambda}\binom{k_s+1}{2}
    +\sum_{j=\lambda+1}^{r-1}k_j^2
    +\sum_{j=i}^{r-1}k_j
\right)
-\sum_{s=1}^{\lambda}\alpha_s k_s}
      }{(q^\eta;q^\eta)_{n-k_1}
        \prod_{j=2}^{r-1}
        (q^\eta;q^\eta)_{k_{j-1}-k_j}
        \,(zq^\eta;q^\eta)_{k_{r-1}}
      }\notag\\
      &\quad\times\frac{\prod_{s=1}^{\lambda}
        (-zq^{\alpha_s};q^\eta)_{k_s}}{(-zq^{\eta-\alpha_1};q^\eta)_n\prod_{s=2}^{\lambda}
        (-zq^{\eta-\alpha_s};q^\eta)_{k_{s-1}}}.\label{eq-4.15}
\end{align}
Noting that for $1\leq s\leq \lambda$,
   \[\alpha_s+\alpha_{\lambda+1-s}=\eta,\]
thus we have
\begin{align*}
    \alpha_n^{(2r-i-1)}(z^2,q^\eta)
    &=(-1)^n z^{(2r-\lambda+1)n-1}
      q^{\eta\left(
          \lambda\binom{n+1}{2}
          +\frac{2r-2\lambda+1}{2}n^2
          -\frac{2r-2i+1}{2}n
      \right)-n\sum_{s=1}^{\lambda}\alpha_s}
      \\
    &\quad\times
      \bigl(1+z^{2r-2i+1}
                 q^{(2r-2i+1)n\eta}\bigr)
      \frac{\prod_{s=1}^{\lambda}
            (-zq^{\alpha_s};q^\eta)_n}
           {\prod_{s=1}^{\lambda}
            (-zq^{\eta-\alpha_s};q^\eta)_n}\frac{(1/z;q^\eta)_\infty}
           {(1/z^2;q^\eta)_\infty}
      \\
    &=(-1)^n z^{(2r-\lambda+1)n-1}
      q^{\frac{\eta}{2}\left(
          (2r-\lambda+1)n^2
          -(2r-2i+1)n
      \right)}
      \\
    &\quad\times
      \bigl(1+z^{2r-2i+1}
                 q^{(2r-2i+1)n\eta}\bigr)
      \frac{(1/z;q^\eta)_\infty}
           {(1/z^2;q^\eta)_\infty}.
\end{align*}
Substituting the bilateral Bailey pair \eqref{eq-4.15} to \eqref{defi-bilateral Bailey pair} with \(a=z^2,\) letting \(n\rightarrow\infty,\) and multiplying both sides by \((q^\eta;q^\eta)_\infty(-zq^{\eta-\alpha_1};q^\eta)_\infty,\) we arrive at
\begin{align*}
    &z^{2(r-i)}
      \sum_{ \boldsymbol{k}\in\Lambda^{(r-1)}}
      \frac{
        z^{\sum_{s=1}^{\lambda}k_s
           +2\sum_{j=\lambda+1}^{r-1}k_j}
        q^{\eta\left(
    \sum_{s=1}^{\lambda}\binom{k_s+1}{2}
    +\sum_{j=\lambda+1}^{r-1}k_j^2
    +\sum_{j=i}^{r-1}k_j
\right)
-\sum_{s=1}^{\lambda}\alpha_s k_s}
      }{
        \prod_{j=2}^{r-1}
        (q^\eta;q^\eta)_{k_{j-1}-k_j}
        \,(zq^\eta;q^\eta)_{k_{r-1}}
      }\notag\\[5pt]
      &\quad\times\frac{\prod_{s=1}^{\lambda}
        (-zq^{\alpha_s};q^\eta)_{k_s}}{\prod_{s=2}^{\lambda}
        (-zq^{\eta-\alpha_s};q^\eta)_{k_{s-1}}}\\[5pt]
        &=\frac{(-zq^{\eta-\alpha_1};q^\eta)_\infty(1/z;q^\eta)_\infty}{z(z^2q^\eta;q^\eta)_\infty(1/z^2;q^\eta)_\infty}\left[\sum_{m\in\mathbb{Z}}(-1)^mz^{(2r-\lambda+1)m}q^{\frac{\eta}{2}\left((2r-\lambda+1)m^2-(2r-2i+1)m\right)}\right.\\[5pt]
        &\hspace{40mm}+z^{2r-2i+1}\sum_{m\in\mathbb{Z}}(-1)^mz^{(2r-\lambda+1)m}q^{\frac{\eta}{2}\left((2r-\lambda+1)m^2+(2r-2i+1)m\right)}\Bigg]\\[5pt]
        &\overset{\eqref{Jacobi triple product}}{=}\frac{
    (-zq^{\eta-\alpha_1};q^\eta)_\infty
    (1/z;q^\eta)_\infty
}{
    z(z^2q^\eta;q^\eta)_\infty
    (1/z^2;q^\eta)_\infty
}
\\
&\quad\times
\Bigg[
\left(
    z^{2r-\lambda+1}q^{\eta(2i-\lambda)/2},
    z^{-(2r-\lambda+1)}
        q^{\eta(4r-2i-\lambda+2)/2},
    q^{\eta(2r-\lambda+1)};
    q^{\eta(2r-\lambda+1)}
\right)_\infty
\\
&\qquad\quad+
z^{2r-2i+1}
\left(
    z^{2r-\lambda+1}
        q^{\eta(4r-2i-\lambda+2)/2},
    z^{-(2r-\lambda+1)}q^{\eta(2i-\lambda)/2},
    q^{\eta(2r-\lambda+1)};
    q^{\eta(2r-\lambda+1)}
\right)_\infty
\Bigg].
\end{align*}
Multiplying  both sides of the above identity by
\[\frac{\prod_{s=2}^\lambda(-zq^{\eta-\alpha_s};q^\eta)_\infty}{z^{2r-2i}},\]
applying 
\begin{align*}
q^{-\alpha_s k_s}
  (-zq^{\alpha_s};q^\eta)_{k_s}=
 z^{k_s}q^{\eta\binom{k_s}{2}}
 (-z^{-1}q^{\eta-\alpha_s-\eta k_s};q^\eta)_{k_s},\quad 1\leq s\leq \lambda,
\end{align*}
and 
\begin{align*}
\frac{(-zq^{\eta-\alpha_s};q^\eta)_\infty}
     {(-zq^{\eta-\alpha_s};q^\eta)_{k_{s-1}}}
=
(-zq^{\eta-\alpha_s+\eta k_{s-1}};q^\eta)_\infty,\quad 2\leq s\leq \lambda, 
\end{align*}
we obtain the identity \eqref{eq-B-conj-odd}. 
\end{proof}

\begin{proof}[Proof of Theorem \ref{thm-B-conj-even}]
    Let $z=q^{2\eta N}$, where $N\in\mathbb Z_{\ge0}$. We begin with the bilateral Bailey pair in Lemma \ref{lem-2.10}, replacing \(q\) by \(q^\eta:\)  
    \begin{align}
        &\alpha_n^{(0)}(z,q^\eta)=(-1)^nz^nq^{\eta n^2}
        \frac{(q^\eta;q^{2\eta})_\infty}
             {(q^\eta/z;q^{2\eta})_\infty},
        \quad
        \beta_n^{(0)}(z,q^\eta)
        =\frac{1}{(zq^{2\eta};q^{2\eta})_n}.
        \label{eq-4.17}
    \end{align}
    We use the specialization \(z=q^{2\eta N}\), with reciprocal \(q\)-shifted factorials interpreted as in that lemma.
    Here $\beta_n^{(0)}=0$ for $n<-N$.\\\\
    Apply Proposition \ref{prop-4.2} to the bilateral Bailey pair
    \eqref{eq-4.17}, we get
\begin{align}
\alpha_n^{(1)}(z,q^\eta)
&=\frac{(-1)^nz^nq^{\eta(n^2-n)}(1+zq^{2\eta n})}{2}
  \frac{(q^\eta;q^{2\eta})_\infty}
       {(q^\eta/z;q^{2\eta})_\infty},
  \notag\\[3pt]
\beta_n^{(1)}(z,q^\eta)
&=\frac{zq^{\eta n}}{(zq^{2\eta};q^{2\eta})_n}.
\label{eq-4.18}
\end{align}
Applying Lemma \ref{lem-bilateral Vailey lemma-rho,sigma,infty}
to the bilateral Bailey pair \eqref{eq-4.18}, we get
\begin{align}
\alpha_n^{(2)}(z,q^\eta)
&=\frac{(-1)^nz^{2n}q^{\eta(2n^2-n)}(1+zq^{2\eta n})}{2}
  \frac{(q^\eta;q^{2\eta})_\infty}
       {(q^\eta/z;q^{2\eta})_\infty},
  \notag\\
\beta_n^{(2)}(z,q^\eta)
&=z\sum_{k_{r-1}\le n}
  \frac{z^{k_{r-1}}q^{\eta(k_{r-1}^2+k_{r-1})}}
       {(q^\eta;q^\eta)_{n-k_{r-1}}
        (zq^{2\eta};q^{2\eta})_{k_{r-1}}}.
\label{eq-4.19}
\end{align}
Alternatively applying Proposition \ref{prop-4.2} and
Lemma \ref{lem-bilateral Vailey lemma-rho,sigma,infty}
to the bilateral Bailey pair \eqref{eq-4.19}
\(r-i-1\) times, we get
\begin{align}
\alpha_n^{(2r-2i)}(z,q^\eta)
&=
\frac{(-1)^n z^{(r-i+1)n}
q^{\eta(r-i+1)n^2-\eta(r-i)n}}{2}
\bigl(1+z^{r-i}q^{2\eta(r-i)n}\bigr)
\frac{(q^\eta;q^{2\eta})_\infty}
     {(q^\eta/z;q^{2\eta})_\infty},
\notag\\
\beta_n^{(2r-2i)}(z,q^\eta)
&=
z^{r-i}
\sum_{n\ge k_i\ge\cdots\ge k_{r-1}}
\frac{
z^{\sum_{j=i}^{r-1}k_j}
q^{\eta\sum_{j=i}^{r-1}(k_j^2+k_j)}
}{
(q^\eta;q^\eta)_{n-k_i}
\prod_{j=i}^{r-2}
(q^\eta;q^\eta)_{k_j-k_{j+1}}
\,(zq^{2\eta};q^{2\eta})_{k_{r-1}}
}.
\label{eq-4.20}
\end{align}
Applying Lemma \ref{lem-bilateral Vailey lemma-rho,sigma,infty}
to the bilateral Bailey pair \eqref{eq-4.20}
\(i-\lambda-1\) times, we get
\begin{align}
\alpha_n^{(2r-i-\lambda-1)}(z,q^\eta)
&=
\frac{(-1)^n z^{(r-\lambda)n}
q^{\eta(r-\lambda)n^2-\eta(r-i)n}}{2}
\bigl(1+z^{r-i}q^{2\eta(r-i)n}\bigr)
\frac{(q^\eta;q^{2\eta})_\infty}
     {(q^\eta/z;q^{2\eta})_\infty},
\notag\\
\beta_n^{(2r-i-\lambda-1)}(z,q^\eta)
&=
z^{r-i}
\sum_{n\ge k_{\lambda+1}\ge\cdots\ge k_{r-1}}
\frac{
z^{\sum_{j=\lambda+1}^{r-1}k_j}
q^{\eta\sum_{j=\lambda+1}^{r-1}k_j^2
+\eta\sum_{j=i}^{r-1}k_j}
}{
(q^\eta;q^\eta)_{n-k_{\lambda+1}}
\prod_{j=\lambda+1}^{r-2}
(q^\eta;q^\eta)_{k_j-k_{j+1}}
\,(zq^{2\eta};q^{2\eta})_{k_{r-1}}
}.
\label{eq-4.22}
\end{align}
The modulus of \(-\sqrt z\,q^{\alpha_s}\) is
\(|q|^{\eta N+\alpha_s}\). Since \(0<\alpha_s<\eta\),
this differs from \(|q|^{\eta m}\) for every \(m\in\mathbb Z\).
The same holds with \(\alpha_s\) replaced by \(\eta-\alpha_s\).
Hence the shifted factorials in Corollary~\ref{coro-4.4}
are well defined and nonzero at every integer index.
Applying Corollary \ref{coro-4.4} to the bilateral Bailey pair \eqref{eq-4.22} and letting \(s=\lambda,\) we get
\begin{align}
\alpha_n^{(2r-i-\lambda)}(z,q^\eta)
&=
\frac{(-\sqrt{z}\,q^{\alpha_\lambda};q^\eta)_n}
     {(-\sqrt{z}\,q^{\eta-\alpha_\lambda};q^\eta)_n}
\frac{(-1)^n z^{(r-\lambda+\frac12)n}
q^{\eta(r-\lambda+\frac12)n^2
-\left(\eta(r-i-\frac12)+\alpha_\lambda\right)n}}{2}
\notag\\
&{}\times
\bigl(1+z^{r-i}q^{2\eta(r-i)n}\bigr)
\frac{(q^\eta;q^{2\eta})_\infty}
     {(q^\eta/z;q^{2\eta})_\infty},
\notag\\
\beta_n^{(2r-i-\lambda)}(z,q^\eta)
&=
\frac{z^{r-i}}
     {(-\sqrt{z}\,q^{\eta-\alpha_\lambda};q^\eta)_n}\notag\\
&\times\sum_{n\ge k_\lambda\ge\cdots\ge k_{r-1}}
\frac{
(-\sqrt{z}\,q^{\alpha_\lambda};q^\eta)_{k_\lambda}
z^{\frac12 k_\lambda+
   \sum_{j=\lambda+1}^{r-1}k_j}
q^{\frac{\eta}{2}k_\lambda^2+
   (\frac{\eta}{2}-\alpha_\lambda)k_\lambda+
   \eta\sum_{j=\lambda+1}^{r-1}k_j^2+
   \eta\sum_{j=i}^{r-1}k_j}
}{
(q^\eta;q^\eta)_{n-k_\lambda}
\prod_{j=\lambda}^{r-2}
(q^\eta;q^\eta)_{k_j-k_{j+1}}
\,(zq^{2\eta};q^{2\eta})_{k_{r-1}}
}.
\end{align}
Similarly, applying Corollary \ref{coro-4.4} $\lambda-1$ times with $s=\lambda-1, \lambda-2,\cdots,1$, we get
\begin{align}
\alpha_n^{(2r-i-1)}(z,q^\eta)
&=
\frac{(-1)^n z^{(r-\frac{\lambda}{2})n}}{2}
q^{\eta(r-\frac{\lambda}{2})n^2
-\left(\eta(r-i-\frac{\lambda}{2})
+\sum_{j=1}^{\lambda}\alpha_j\right)n}
\bigl(1+z^{r-i}q^{2\eta(r-i)n}\bigr)
\notag\\
&\qquad{}\times \frac{(q^\eta;q^{2\eta})_\infty}
     {(q^\eta/z;q^{2\eta})_\infty}
\prod_{j=1}^{\lambda}
\frac{(-\sqrt{z}\,q^{\alpha_j};q^\eta)_n}
     {(-\sqrt{z}\,q^{\eta-\alpha_j};q^\eta)_n},
\notag\\
\beta_n^{(2r-i-1)}(z,q^\eta)
&=
z^{r-i}
\sum_{n\ge k_1\ge\cdots\ge k_{r-1}}
\frac{
z^{\frac12\sum_{j=1}^{\lambda}k_j
+\sum_{j=\lambda+1}^{r-1}k_j}
q^{\frac{\eta}{2}\sum_{j=1}^{\lambda}k_j^2
+\eta\sum_{j=\lambda+1}^{r-1}k_j^2
+\sum_{j=1}^{\lambda}
(\frac{\eta}{2}-\alpha_j)k_j
+\eta\sum_{j=i}^{r-1}k_j}
}{
(q^\eta;q^\eta)_{n-k_1}
\prod_{j=1}^{r-2}
(q^\eta;q^\eta)_{k_j-k_{j+1}}
\,(zq^{2\eta};q^{2\eta})_{k_{r-1}}
}
\notag\\
&\qquad{}\times
\frac{\prod_{j=1}^{\lambda}
(-\sqrt{z}\,q^{\alpha_j};q^\eta)_{k_j}
}{
(-\sqrt{z}q^{\eta-\alpha_1};q^\eta)_n\prod_{j=2}^{\lambda}
(-\sqrt{z}\,q^{\eta-\alpha_j};q^\eta)_{k_{j-1}}
}.\label{eq-4.24}
\end{align}
Noting that for $1\leq s\leq \lambda$,
   \[\alpha_s+\alpha_{\lambda+1-s}=\eta,\]
thus we have
\begin{align*}
\alpha_n^{(2r-i-1)}(z,q^\eta)
&=
\frac{(-1)^nz^{\frac{(2r-\lambda)n}{2}}}{2}
q^{\eta\left(
\lambda\binom{n+1}{2}
+(r-\lambda)n^2-(r-i)n
\right)-n\sum_{s=1}^{\lambda}\alpha_s}
\notag\\
&\qquad{}\times
\bigl(1+z^{r-i}q^{2\eta(r-i)n}\bigr)
\frac{
\prod_{s=1}^{\lambda}
(-\sqrt{z}\,q^{\alpha_s};q^\eta)_n
}{
\prod_{s=1}^{\lambda}
(-\sqrt{z}\,q^{\eta-\alpha_s};q^\eta)_n
}
\frac{(q^\eta;q^{2\eta})_\infty}
     {(q^\eta/z;q^{2\eta})_\infty}
\notag\\
&=
\frac{(-1)^nz^{\frac{(2r-\lambda)n}{2}}}{2}
q^{\frac{\eta}{2}
\left((2r-\lambda)n^2-2(r-i)n\right)}
\bigl(1+z^{r-i}q^{2\eta(r-i)n}\bigr)
\frac{(q^\eta;q^{2\eta})_\infty}
     {(q^\eta/z;q^{2\eta})_\infty}.
\end{align*}
Substituting the bilateral Bailey pair \eqref{eq-4.24} to \eqref{defi-bilateral Bailey pair} with \(a=z,\) letting \(n\rightarrow\infty,\) and multiplying both sides by \((q^\eta;q^\eta)_\infty(-\sqrt{z}q^{\eta-\alpha_1};q^\eta)_\infty,\) we arrive at
\begin{align*}
    &z^{r-i}
\sum_{\boldsymbol{k}\in\Lambda^{(r-1)}}
\frac{
z^{\frac12\sum_{j=1}^{\lambda}k_j
+\sum_{j=\lambda+1}^{r-1}k_j}
q^{\frac{\eta}{2}\sum_{j=1}^{\lambda}k_j^2
+\eta\sum_{j=\lambda+1}^{r-1}k_j^2
+\sum_{j=1}^{\lambda}
(\frac{\eta}{2}-\alpha_j)k_j
+\eta\sum_{j=i}^{r-1}k_j}
}{
\prod_{j=1}^{r-2}
(q^\eta;q^\eta)_{k_j-k_{j+1}}
\,(zq^{2\eta};q^{2\eta})_{k_{r-1}}
}
\notag\\
&\qquad{}\times
\frac{\prod_{j=1}^{\lambda}
(-\sqrt{z}\,q^{\alpha_j};q^\eta)_{k_j}
}{\prod_{j=2}^{\lambda}
(-\sqrt{z}\,q^{\eta-\alpha_j};q^\eta)_{k_{j-1}}
}\\[5pt]
&\qquad=\frac{(-\sqrt{z}q^{\eta-\alpha_1};q^\eta)_\infty(q^\eta;q^{2\eta})_\infty}{2(zq^\eta;q^\eta)_\infty(q^\eta/z;q^{2\eta})_\infty}\left[\sum_{m\in\mathbb Z}(-1)^mz^{\frac{(2r-\lambda)m}{2}}q^{\frac{\eta}{2}
\left((2r-\lambda)m^2-2(r-i)m\right)}\right.\\[5pt]
&\hspace{40mm}+\left.z^{r-i}\sum_{m\in\mathbb Z}(-1)^mz^{\frac{(2r-\lambda)m}{2}}q^{\frac{\eta}{2}
\left((2r-\lambda)m^2+2(r-i)m\right)}\right]\\[5pt]
&\overset{\eqref{Jacobi triple product}}{=}
\frac{
(-\sqrt{z}\,q^{\eta-\alpha_1};q^\eta)_\infty
(q^\eta;q^{2\eta})_\infty
(q^{\eta(2r-\lambda)};q^{\eta(2r-\lambda)})_\infty
}{
2(zq^\eta;q^\eta)_\infty
(q^\eta/z;q^{2\eta})_\infty
}
\\
&\qquad\qquad{}\times
\Biggl[
\left(
z^{r-\frac{\lambda}{2}}q^{\eta(i-\frac{\lambda}{2})},
z^{-r+\frac{\lambda}{2}}q^{\eta(2r-i-\frac{\lambda}{2})};
q^{\eta(2r-\lambda)}
\right)_\infty
\\
&\qquad\qquad\qquad\qquad{}
+z^{r-i}
\left(
z^{r-\frac{\lambda}{2}}q^{\eta(2r-i-\frac{\lambda}{2})},
z^{-r+\frac{\lambda}{2}}q^{\eta(i-\frac{\lambda}{2})};
q^{\eta(2r-\lambda)}
\right)_\infty
\Biggr].
\end{align*}
Multiplying  both sides of the above identity by
\[\frac{\prod_{s=2}^\lambda(-\sqrt{z}q^{\eta-\alpha_s};q^\eta)_\infty}{z^{r-i}},\]
applying 
\begin{align*}
q^{-\alpha_s k_s}
  (-z^{\frac{1}{2}}q^{\alpha_s};q^\eta)_{k_s}=
 z^{\frac{k_s}{2}}q^{\eta\binom{k_s}{2}}
 (-z^{-\frac{1}{2}}q^{\eta-\alpha_s-\eta k_s};q^\eta)_{k_s},
 \quad 1\leq s\leq \lambda,
\end{align*}
and 
\begin{align*}
\frac{(-z^{\frac{1}{2}}q^{\eta-\alpha_s};q^\eta)_\infty}
     {(-z^{\frac{1}{2}}q^{\eta-\alpha_s};q^\eta)_{k_{s-1}}}
=
(-z^{\frac{1}{2}}q^{\eta-\alpha_s+\eta k_{s-1}};q^\eta)_\infty,
\quad 2\leq s\leq \lambda, 
\end{align*}
we get the identity \eqref{eq-B-conj-even}. 
\end{proof}

\vskip 0.2cm
\noindent{\bf Acknowledgment.} This work
was supported by the National Natural Science Foundation of China.

\vskip 0.2cm
\noindent{\bf Declaration of AI use.} ChatGPT was used to explore
possible proof strategies and calculations. It was
also used to improve the language of the manuscript. The authors take
full  responsibility  for the content of the article.

\end{document}